\documentclass[11pt,a4paper]{article}
\usepackage[margin=2.6cm]{geometry}
\usepackage{amsmath,amssymb,amsthm}
\usepackage{bm}
\usepackage{booktabs}
\usepackage{enumitem}
\usepackage{xcolor}
\usepackage[colorlinks=true,linkcolor=blue,citecolor=blue,urlcolor=blue]{hyperref}

\newcommand{\Db}{\mathbf{D}_b}
\newcommand{\Ds}{\mathbf{D}_s}
\newcommand{\Bb}{\mathbf{B}_b}
\newcommand{\Bs}{\mathbf{B}_s}
\newcommand{\Ke}{\mathbf{K}^e}
\newcommand{\KA}{\mathrm{KA}}
\newcommand{\MIN}{\mathrm{MIN3}}
\newcommand{\half}{\tfrac12}
\newcommand{\bS}{\mathbf{S}}

\theoremstyle{remark}
\newtheorem{remark}{Remark}

\title{A Virtually Unknown Finite Element Closely Related to\\
Tessler--Hughes's 9 DOF Reissner--Mindlin Triangle}
\author{Xuefeng LIU\thanks{Professor, Department of Information and Sciences,
Tokyo Woman's Christian University, 2-6-1 Zempukuji, Suginami-ku, Tokyo
167-8585, Japan. E-mail: \texttt{xfliu@lab.twcu.ac.jp}}}
\date{Nov. 20, 2026}

\begin{document}
\maketitle

\begin{abstract}
\noindent
This note shows that the triangular Reissner--Mindlin plate bending element
published by Kikuchi and Ando in 1971~\cite{kikuchi1971} and the well-known
MIN3 element of Tessler and Hughes (1985)~\cite{tessler1985} have, for any
common transverse-shear correction factor, \emph{identical} element stiffness
matrices; the two published elements differ only in the choice of that factor.
The coincidence is remarkable because the two derivations start from different
guiding ideas: Kikuchi--Ando impose an \emph{interior} condition (consistency
between the second derivatives of the deflection and the first derivatives of
the rotations), whereas Tessler--Hughes impose a \emph{boundary} condition
(constant tangential shear strain along each edge).  The equivalence is
demonstrated in two ways: first, at the element level, by reducing both
published deflection fields to one and the same set of explicit shape
functions that any reader can verify directly; second, by a short argument,
using neither shape functions nor element matrices, that the interior
and boundary conditions select the same unique quadratic deflection.  The
element-dependent shear correction factor of Tessler and Hughes, which removes
the thin-plate locking that the classical factor $k=5/6$ cannot, remains their
distinct and decisive contribution.
\end{abstract}

\section{Introduction}
\label{sec:intro}
Plate bending finite elements are indispensable tools in structural CAE,
and have been proposed, improved and tuned repeatedly.  At an early stage of
such trials, the developed elements were mostly based on the Kirchhoff(--Love)
plate theory \cite{zienkiewicz2013,washizu1982}, but they often encountered
the $C^1$ continuity problem: it is theoretically desirable to use deflections
which are continuous up to the first-order derivatives.  Unfortunately, such
deflections are very complicated and difficult to implement
\cite{zienkiewicz2013}.

Another approach is to add two rotations besides the deflection, so that $C^0$
fields can be used for all the displacements.  But such a formulation, i.e.,
the Reissner--Mindlin (RM) plate theory
\cite{reissner1945,mindlin1951,washizu1982}, frequently suffers not only from
zero-energy modes but also from the shear locking phenomenon when implemented
as FEMs: the latter means that the calculated deflection and rotations are
often far smaller than the exact ones in the thin-plate range.
Thus a number of RM elements have been proposed, and the Tessler--Hughes 9 DOF
triangular element, often called MIN3, is a typical successful one, which
performs well even for thin plates with moderately fine meshes
\cite{tessler1985}.

The author began his research career under the guidance of
Prof. Kikuchi, who published at least three papers on RM elements
\cite{kikuchi1971,kikuchiishii1999,kikuchi-ishi-takahashi-2005}.
The author carefully studied these papers, particularly the
Kikuchi--Ando triangle (KA), and was also familiar with the work
of Tessler--Hughes. Prof. Kikuchi mentioned that he had received
valuable advice from Prof. Tezduyar regarding references on
RM elements, including MIN3; see \cite{kikuchiishii1999}.
Recently, the author noticed a resemblance between MIN3 and KA,
although he had previously regarded them as distinct elements.
A closer analysis, however, revealed that the two elements are
in fact identical. The details of this analysis are presented below.

\medskip

The Kikuchi--Ando element appeared in 1971 in the \emph{Journal of Nuclear
Science and Technology}~\cite{kikuchi1971}, a venue seldom consulted by the
finite element and structural mechanics communities.  By contrast, MIN3 was published in \emph{Computer Methods in Applied Mechanics and
Engineering}~\cite{tessler1985}, a leading journal of exactly the community
that develops and uses plate elements.  In keeping with the
journal's format for short contributions, KA's paper is a three-page note:
the derivation is stated tersely and the element is given by a single
compact formula, without the detailed exposition that would have made its
structure apparent.  The paper has accordingly been rarely cited in the
subsequent plate-bending literature, which may explain why its relation to
MIN3 has gone unnoticed for more than five decades.

\medskip

The main findings are as follows.
\begin{enumerate}[label=(\arabic*),leftmargin=2.2em,itemsep=2pt]
\item For every non-degenerate triangle and every common transverse-shear
correction factor $k>0$, the $9\times 9$ element stiffness matrices of KA and
MIN3 coincide exactly: $\Ke_{\KA}(k)=\Ke_{\MIN}(k)$.  The only difference
between the two \emph{published} elements is the value of $k$: Kikuchi--Ando
use the classical $k=5/6$, while Tessler--Hughes use an element-dependent
factor which avoids shear locking (Section~\ref{sec:comparison}).
\item The identity is remarkable because the two constructions follow
different principles: KA determines the deflection by an \emph{interior}
curvature-consistency condition, MIN3 by a \emph{boundary} (edge-wise
Kirchhoff-type) shear constraint.  Section~\ref{sec:comparison} verifies the
identity concretely via explicit shape functions; Section~\ref{sec:whyproof}
explains why the two principles must select the same deflection on a
triangle.
\item Combining the identity with the result of Lyly \cite{lyly2000}, the KA
element of 1971 is the earliest known member of the equivalence class
consisting of MIN3, the stabilised MITC3, and the T3BL element.
\end{enumerate}
Nothing here diminishes the standing of MIN3: the decisive ingredient that
makes the element practical --- the element-dependent shear correction factor,
together with the supporting analysis and numerical evidence --- belongs
entirely to Tessler and Hughes \cite{tessler1985}.

\section{Brief Review of Reissner--Mindlin (RM) Plate Theory}
\label{sec:rm}
Let us review the Reissner--Mindlin theory for moderately thick plates after
Hughes and Washizu \cite{hughes1987fem,washizu1982}, with some comments on
notation.  We introduce Cartesian coordinates $\{x,y,z\}$ or
$\{x_1,x_2,x_3\}$ in the 3D Euclidean space.

A plate is a thin cylindrical solid occupying the closure of
$\Omega \times (-\frac{t}{2},\frac{t}{2})$, where $\Omega$ is a bounded 2D
domain and $t>0$ is the thickness, which is small compared with the size of
$\Omega$.  The displacements $\{u_1,u_2,w\}=\{u,v,w\}$ are the translations of
a point $\{x_1,x_2,x_3\}=\{x,y,z\}$ under (small, in our cases) deformation.
We introduce the rotations $\theta_x$ and $\theta_y$ of the middle surface
$z=0$ of the plate, where the former is about the negative direction of the
$y$-axis and the latter about the positive direction of the $x$-axis.  The
displacements induced by the rotations are assumed as
$$
u=-z \theta_x(x,y),~~v=- z \theta_y(x,y), ~~w=w(x,y).
$$
Alternatively, we may use the negatives of these rotations, i.e.,
\begin{equation}
\varphi = -\theta_x, \qquad \psi = -\theta_y,
\label{eq:phipsi}
\end{equation}
which are positive if the upper side of the plate is stretched.  The pair
$(\varphi,\psi)$ is exactly the notation of Kikuchi--Ando \cite{kikuchi1971},
and it will be used in the element analysis from
Section~\ref{sec:analysis} on.

We will use engineering strains, measures of local deformation, as follows:
$$ \varepsilon_x = \frac{\partial u}{\partial x},~~\varepsilon_y = \frac{\partial v}{\partial y},~~\varepsilon_z = \frac{\partial w}{\partial z},~~\gamma_{xy} = \frac{\partial u}{\partial y} + \frac{\partial v}{\partial x},~~\gamma_{xz} = \frac{\partial u}{\partial z} + \frac{\partial w}{\partial x}, ~~\gamma_{yz} = \frac{\partial v}{\partial z} + \frac{\partial w}{\partial y},
$$
where the $\varepsilon$'s are normal strains and the $\gamma$'s shear strains.
In particular, $\gamma_{xz}$ and $\gamma_{yz}$ are called transverse shear
strains.  Then the strains of the plate are given by
$$
 \varepsilon_x = -z \frac{\partial \theta_x}{\partial x},~~\varepsilon_y = -z\frac{\partial \theta_y}{\partial y}, ~~\gamma_{xy} = -z\left(\frac{\partial \theta_x}{\partial y} + \frac{\partial \theta_y}{\partial x}\right), ~~\gamma_{xz} = - \theta_x + \frac{\partial w}{\partial x}, ~~\gamma_{yz} = -\theta_y +  \frac{\partial w}{\partial y},
$$
where $\varepsilon_z$ is calculated from the other strains by using the plane
stress hypothesis to be explained below.  In the Kirchhoff theory the
transverse shear strains are set equal to zero, so that
$\theta_x = \partial w/\partial x$ and $\theta_y = \partial w/\partial y$.
In the notation \eqref{eq:phipsi},
\begin{equation}
\gamma_{xz} = \frac{\partial w}{\partial x} + \varphi, \qquad
\gamma_{yz} = \frac{\partial w}{\partial y} + \psi .
\label{eq:gammaphi}
\end{equation}

Corresponding to the strains, we consider the local internal forces called
stresses: normal stresses $\{\sigma_x,\sigma_y,\sigma_z\}$ and shear stresses
$\{\tau_{xy},\tau_{xz},\tau_{yz}\}$.  We assume that the plate is homogeneous
and isotropic.  Moreover, we employ the plane stress assumption that
$\sigma_z$ is negligible compared with the other stress components.  Then,
using Young's modulus $E$ and Poisson's ratio $\nu$ ($0 < \nu < 1/2$), we have
the following relation between stresses and strains:
$$
\begin{bmatrix}
  \sigma_x \\ \sigma_y \\ \tau_{xy} \\
\end{bmatrix}
=\dfrac{E}{1-\nu^2}
\begin{bmatrix}
 1  & \nu &  0 \\  \nu  & 1 &  0 \\ 0 & 0 & \frac{1-\nu}{2} \\
\end{bmatrix}
z\bm \kappa,
~~\bm \tau =
\begin{bmatrix}
  \tau_{xz} \\ \tau_{yz} \\
\end{bmatrix}
=G
\begin{bmatrix}
 \gamma_{xz} \\ \gamma_{yz} \\
\end{bmatrix}
,~~
$$
with
$$
\bm \kappa := -
\begin{bmatrix}
  {\partial \theta_x}/{\partial x} \\ {\partial \theta_y}/{\partial y}  \\     {\partial \theta_x}/{\partial y} + {\partial \theta_y}/{\partial x} \\
\end{bmatrix}
=
\begin{bmatrix}
  {\partial \varphi}/{\partial x} \\ {\partial \psi}/{\partial y}  \\     {\partial \varphi}/{\partial y} + {\partial \psi}/{\partial x} \\
\end{bmatrix}
,
$$
where $G=\dfrac{E}{2(1+\nu)}$ is the shear modulus.

We will use the stress resultants, i.e., the bending moments
$\bm M= \{M_x,M_y,M_{xy}\}^T$ and the transverse shear forces
$\bm Q =\{Q_x,Q_y\}^T$.  Using
$\displaystyle \int_{-t/2}^{t/2} z^2\,dz = t^3/12$, the final expressions are
$$
\bm M = \int_{-t/2}^{t/2}
\begin{bmatrix}
  \sigma_x \\ \sigma_y \\ \tau_{xy} \\
\end{bmatrix}
z\,dz = D
\begin{bmatrix}
 1  & \nu &  0 \\  \nu  & 1 &  0 \\ 0 & 0 & \frac{1-\nu}{2} \\
\end{bmatrix}
\bm \kappa,~~
\bm Q =\int_{-t/2}^{t/2} \bm \tau \,dz
= kGt
\begin{bmatrix}
  \gamma_{xz} \\ \gamma_{yz} \\
\end{bmatrix}
,~~
$$
where $D=\dfrac{Et^3}{12(1-\nu^2)}$ is called the bending rigidity and $k$ is
the shear correction factor taking account of the non-uniform distribution of
the transverse shears along the $z$-axis.  As a concrete value of $k$,
$5/6=0.833333\ldots$ is usually used after Reissner, although Mindlin proposed
$k=\pi^2/12=0.822467\ldots$.

The total potential energy of the plate under a distributed lateral load $f$
per unit area of the middle surface is
\begin{equation}
\Pi(w,\varphi,\psi)
= \half\int_\Omega \bm{\kappa}^\top \Db\,\bm{\kappa}\,d\Omega
+ \half\int_\Omega \bm{\gamma}^\top \Ds\,\bm{\gamma}\,d\Omega
- \int_\Omega f\,w\,d\Omega,
\qquad
\bm\gamma := \begin{bmatrix}\gamma_{xz}\\ \gamma_{yz}\end{bmatrix},
\label{eq:energy}
\end{equation}
with
$\Db = D\bigl[\begin{smallmatrix}1&\nu&0\\ \nu&1&0\\ 0&0&(1-\nu)/2\end{smallmatrix}\bigr]$
and $\Ds = k\,Gt\,\mathbf{I}_2$.  The Euler equations are obtained in the
usual way and given by
$$
\frac{\partial M_x}{\partial x}+\frac{\partial M_{xy}}{\partial y} - Q_x = 0,~~
\frac{\partial M_{xy}}{\partial x}+\frac{\partial M_{y}}{\partial y} - Q_y = 0,~~
\frac{\partial Q_{x}}{\partial x} + \frac{\partial Q_{y}}{\partial y} + f = 0.
$$

Both elements considered below are conforming displacement elements for the
functional \eqref{eq:energy}; they differ (apparently) only in how the
deflection $w$ is interpolated inside each triangle, and in the choice of $k$.

\section{Analysis of Tessler--Hughes and Kikuchi--Ando Triangles}
\label{sec:analysis}

\paragraph{Element setting and notation.}
Consider a non-degenerate triangle with vertices
$\mathbf{x}_1,\mathbf{x}_2,\mathbf{x}_3$ numbered counter-clockwise, of area
$A$, with area coordinates $L_1,L_2,L_3$.  The degrees of freedom are
$(w_i,\varphi_i,\psi_i)$ at each vertex, collected in
$\mathbf{u}^e=(w_1,\varphi_1,\psi_1,\ldots,w_3,\varphi_3,\psi_3)^\top
\in\mathbb{R}^9$.  Following Kikuchi--Ando we write
\begin{equation}
b_i=\frac{\partial L_i}{\partial x}=\frac{y_j-y_k}{2A},\qquad
c_i=\frac{\partial L_i}{\partial y}=\frac{x_k-x_j}{2A},
\qquad (i,j,k)\ \text{cyclic}.
\label{eq:bc}
\end{equation}
Two elementary identities are used repeatedly.  From
$\sum_i L_i \equiv 1$,
\begin{equation}
\textstyle\sum_{i=1}^3 b_i = 0, \qquad \sum_{i=1}^3 c_i = 0 ;
\label{eq:sumzero}
\end{equation}
and for $(i,j,k)$ a \emph{cyclic} permutation of $(1,2,3)$,
\begin{equation}
b_i c_j - c_i b_j = \frac{1}{2A}
\label{eq:cross}
\end{equation}
(since $(2A)^2(b_ic_j-c_ib_j)$ is the cross product of the
edge vectors $\mathbf{x}_i-\mathbf{x}_k$ and $\mathbf{x}_j-\mathbf{x}_k$,
i.e.\ $2A$ for counter-clockwise numbering); for an \emph{anti-cyclic} pair
the sign of \eqref{eq:cross} is reversed.

\paragraph{Caution on comparing the two source papers.}
The two papers use different symbols and, crucially, \emph{different rotation
conventions}; see Table~\ref{tab:concordance}.  Kikuchi--Ando's
$(\varphi,\psi)$ are ours, cf.\ \eqref{eq:phipsi}--\eqref{eq:gammaphi}.
Tessler--Hughes define $\gamma_{xz}=w_{,x}+\theta_y$ and
$\gamma_{yz}=w_{,y}+\theta_x$ [their Eq.~(2.2)], so \emph{their} $\theta_y$
pairs with the $x$-shear; the dictionary is therefore
\begin{equation}
\varphi = \theta_y^{\text{T--H}},
\qquad
\psi = \theta_x^{\text{T--H}} .
\label{eq:dict}
\end{equation}
Overlooking this swap is the single easiest way to reach a wrong conclusion
when comparing the two papers.  Likewise, Tessler--Hughes use the edge
projections $a_i,b_i^{\text{T--H}}$ of their Fig.~2 instead of the gradients
\eqref{eq:bc}; with their index rule ($a_i^{\text{T--H}} = x_{i+2}-x_{i+1}$,
$b_i^{\text{T--H}} = y_{i+1}-y_{i+2}$, indices mod~3) one line gives
\begin{equation}
a_i^{\text{T--H}} = 2A\,c_i, \qquad b_i^{\text{T--H}} = 2A\,b_i .
\label{eq:abdict}
\end{equation}

\begin{table}[htb]
\centering\small
\caption{Symbol concordance.  Equation and figure numbers refer to the source
papers.  ``K--A'' $=$ Kikuchi--Ando 1971 \cite{kikuchi1971}; ``T--H'' $=$
Tessler--Hughes 1985 \cite{tessler1985}.}
\label{tab:concordance}
\begin{tabular}{@{}llll@{}}
\toprule
Quantity & K--A 1971 & T--H 1985 & This note \\
\midrule
thickness & $t$ & $h$ & $t$ \\
deflection & $w$ & $w$ & $w$ \\
rotation paired with $x$-shear & $\varphi$ [Eq.~(1),(2)] & $\theta_y$ [Eq.~(2.2)] & $\varphi$ \\
rotation paired with $y$-shear & $\psi$ [Eq.~(1),(2)] & $\theta_x$ [Eq.~(2.2)] & $\psi$ \\
shear strain & $w_{,x}+\varphi$ [Eq.~(2)] & $\gamma_{xz}=w_{,x}+\theta_y$ [Eq.~(2.2)] & $\gamma_{xz} = w_{,x}+\varphi$ \\
              & $w_{,y}+\psi$ [Eq.~(2)] & $\gamma_{yz}=w_{,y}+\theta_x$ [Eq.~(2.2)] & $\gamma_{yz} = w_{,y}+\psi$ \\
area coordinates & $L_i$ & $\xi_i$ & $L_i$ \\
geometric coeff. & $b_i=\partial L_i/\partial x$ & $a_i = x_j - x_k$\ \,[Fig.~2] & $b_i$ \\
                  & $c_i=\partial L_i/\partial y$ & $b_i = y_k - y_j$\ \,[Fig.~2] & $c_i$ \\
correction factor & $k=5/6$ [Eq.~(2)] & $k^2\phi^2$, $C=2$ [(6.21), \S8] & $k_{\mathrm{tot}}=\tfrac56\phi^2$ \\
\bottomrule
\end{tabular}
\end{table}

\paragraph{The bending part is shared.}
Both elements interpolate the rotations \emph{linearly},
$\varphi=\sum_i \varphi_i L_i$, $\psi=\sum_i \psi_i L_i$
[K--A Eq.~(3), second line; T--H Eq.~(4.5)].  The curvature $\bm\kappa$ in
\eqref{eq:energy} contains only rotation derivatives, so it is
\emph{constant} on the element, and the bending stiffness
$\mathbf{K}_b = A\,\Bb^\top \Db \Bb$ (with the standard constant-curvature
matrix $\Bb$ built from the $b_i,c_i$) is the same matrix for both elements
--- the deflection $w$ does not enter the bending energy at all.  The entire
comparison therefore reduces to the transverse-shear part, i.e., to the
interpolation of $w$.

\subsection{Tessler--Hughes triangle: MIN3}
\label{sec:min3}

Tessler and Hughes start from the six-node quadratic deflection
[their Eqs.~(4.4), (4.4a)]
\begin{equation}
\label{eq:w-TH}
w=\sum_{i=1}^{6} N_i w_i,\qquad
N_i = \xi_i(2\xi_i-1),\quad N_{i+3}=4\xi_i\xi_{i+1}\ (i=1,2,3),
\end{equation}
with linear rotations [their Eq.~(4.5)], and eliminate the three mid-edge
deflections by the \emph{continuous shear edge constraint}
[their Eq.~(4.6)]:
\begin{equation}
\frac{\partial \gamma_s}{\partial s}
= \frac{\partial}{\partial s}\bigl(w_{,s}+\theta_s\bigr) = 0
\qquad\text{on each of the three edges,}
\label{eq:th46}
\end{equation}
where $s$ is the arc length along an edge and
$\gamma_s$ is the component of the shear strain $\bm\gamma$ along that edge
($\theta_s$ denotes the corresponding tangential projection of
$(\varphi,\psi)$).  Condition \eqref{eq:th46} says that the tangential shear
strain is \emph{constant along every edge} --- an edge-wise, Kirchhoff-type
condition imposed on the element \emph{boundary}.  It also makes the
tangential shear strain of two elements sharing an edge agree in a natural,
interpolation-consistent way.

The resulting mid-edge value follows from \eqref{eq:th46} by a four-line
``beam'' argument.  Fix an edge with endpoints $i,j$, length $\ell$, and
arc-length coordinate $s\in[0,\ell]$.  On this edge $w$ is quadratic in $s$
(the trace of a quadratic polynomial) with endpoint values $w_i,w_j$ and
mid-edge value $w_m$, and $\theta_s$ is linear in $s$.  Note that  \eqref{eq:th46} means
$w_{,ss}=-\theta_{s,s}=-(\theta_{sj}-\theta_{si})/\ell$.  For a quadratic,
$w_{,ss}=4(w_i+w_j-2w_m)/\ell^2$, so
$w_m = \half (w_i+w_j) + \tfrac{\ell}{8}(\theta_{sj}-\theta_{si})$.
With $\theta_s=[\,(x_j-x_i)\varphi+(y_j-y_i)\psi\,]/\ell$ (projection of the
rotation pair on the edge direction):
\begin{equation}
w_m = \half (w_i+w_j)
+ \tfrac18\bigl[(x_j-x_i)(\varphi_j-\varphi_i)+(y_j-y_i)(\psi_j-\psi_i)\bigr].
\label{eq:wmid}
\end{equation}
This agrees exactly with the printed T--H Eq.~(4.7),
$w_{i+3}=\half(w_i+w_j)+\tfrac18[\,b_k^{\text{T--H}}(\theta_{xi}-\theta_{xj})
+a_k^{\text{T--H}}(\theta_{yj}-\theta_{yi})]$ with $(j,k)=(i{+}1,i{+}2)$:
substituting $a_k^{\text{T--H}}=x_j-x_i$, $b_k^{\text{T--H}}=y_i-y_j$ from
\eqref{eq:abdict} and the rotation dictionary \eqref{eq:dict} reproduces
\eqref{eq:wmid} --- including the sign asymmetry between the two brackets of
their (4.7), which is an artefact of the rotation convention, not a typo.

For the edge $(i,j)$ \emph{opposite} node $k$, with $(i,j,k)$ cyclic,
definition \eqref{eq:bc} gives $x_j-x_i=2A\,c_k$ and $y_j-y_i=-2A\,b_k$, so
\eqref{eq:wmid} takes the area-coordinate form
\begin{equation}
w_m = \half (w_i+w_j)
+ \frac{A}{4}\bigl[c_k(\varphi_j-\varphi_i) - b_k(\psi_j-\psi_i)\bigr].
\label{eq:wmid2}
\end{equation}
Applying the quadratic interpolation to $L_i$ ($i=1,2,3$), we have 
\begin{equation}
\label{eq:Li-Ni-relation}
	L_i = N_i + \half\bigl(N_{m}^{(1)}+N_{m}^{(2)}\bigr),\text{ hence, } 
N_i =L_i-  \half\bigl(N_{m}^{(1)}+N_{m}^{(2)}\bigr), 
\end{equation}
where $N_m^{(1,2)}$ are the two mid-edge bubble functions adjacent to vertex
$i$.
Substituting \eqref{eq:wmid2} and \eqref{eq:Li-Ni-relation} into \eqref{eq:w-TH} and writing each mid-edge bubble as
$4L_iL_j$, the condensed nine-DOF deflection of MIN3 [T--H Eq.~(4.8)] reads,
in our notation,
\begin{equation}
w^{\MIN}=\sum_i w_i L_i
+ A\!\!\sum_{(i,j,k)\ \text{cyclic}}\!\! L_iL_j\,
\bigl[c_k(\varphi_j-\varphi_i) - b_k(\psi_j-\psi_i)\bigr].
\label{eq:wmin3}
\end{equation}

Finally, Tessler--Hughes replace the classical correction factor by an
element-dependent one, $k_{\mathrm{tot}}=\tfrac56\phi^2$ [their Eqs.~(6.21),
(6.22); they write the factor as $\varphi^2$, which we render as $\phi^2$ to
avoid any confusion with the rotation $\varphi$].  Its role is discussed in
Section~\ref{sec:comparison}.

\subsection{Kikuchi--Ando triangle: KA}
\label{sec:ka}

Kikuchi and Ando also use linear rotations, and enrich the vertex-interpolated
deflection by quadratic edge bubbles.  Equation~(3) of \cite{kikuchi1971}
defines (in their own symbols, which coincide with ours)
\begin{equation}
w^{\KA}=\sum_{i=1}^3\Bigl\{ w_i L_i
+ \sum_{j=1}^3 2A^2\,(\varphi_i c_j-\psi_i b_j)(b_i c_j-c_i b_j)\,L_k L_l \Bigr\},
\label{eq:ka3}
\end{equation}
where the printed subscript rule reads ``$(i,k,l)=(1,2,3)$ (in cyclic
order)''.  The bubble subscripts $(k,l)$ are to be read as following the
\emph{inner} summation index $j$, i.e.\
$L_kL_l = L_{j+1}L_{j+2}$ (indices mod 3), so that
\begin{equation}
w^{\KA}=\sum_i w_i L_i + \sum_{j=1}^3 d_j\, L_{j+1}L_{j+2},
\qquad
d_j = 2A^2 \sum_{i=1}^3 (\varphi_i c_j-\psi_i b_j)(b_i c_j-c_i b_j).
\label{eq:ka3j}
\end{equation}
Here $L_{j+1}L_{j+2}$ is the quadratic bubble of the edge \emph{opposite}
node $j$: it vanishes at all three vertices, equals $\tfrac14$ at the midpoint
of that edge, and vanishes at the other two midpoints.

The one-line index rule of the 1971 note is compressed, and a reader might be
tempted to tie $(k,l)$ to the outer index $i$ instead.  Two pieces of internal
evidence fix the reading \eqref{eq:ka3j} as the intended one.
\begin{enumerate}[label=(\alph*),leftmargin=2.2em,itemsep=2pt]
\item \emph{Rigid-body modes.}  For a rigid rotation
$\varphi\equiv\varphi_0$, $\psi\equiv0$, identity \eqref{eq:sumzero}
telescopes the $i$-sum in \eqref{eq:ka3j}:
\[
d_j = 2A^2\varphi_0\, c_j\Bigl(c_j\!\sum_i b_i - b_j\!\sum_i c_i\Bigr)=0 ,
\]
so the enrichment vanishes and all three rigid-body modes are reproduced
exactly, as any admissible element must.  Tying the bubble to $i$ destroys
this cancellation and yields an element that cannot represent rigid rotations.
\item \emph{The paper's own design equation.}  Kikuchi--Ando's guiding
condition is their Eq.~(4): the deflection must be \emph{curvature-consistent}
with the rotation field throughout the element \emph{interior},
\begin{equation}
-w_{,xx}=\varphi_{,x},\qquad
-w_{,yy}=\psi_{,y},\qquad
-2w_{,xy}=\varphi_{,y}+\psi_{,x}
\qquad\text{in the element,}
\label{eq:ka4}
\end{equation}
so that, in their words, ``any single element can now express all pure
bending modes''.  Take a pure-bending state $\varphi=\kappa x$ ($\kappa$
constant, all other nodal data zero), i.e.\ $\varphi_i=\kappa x_i$;
\eqref{eq:ka4} requires $-w_{,xx}=\kappa$.  Using
$\partial^2(L_{j+1}L_{j+2})/\partial x^2 = 2b_{j+1}b_{j+2}$ and
\eqref{eq:ka3j}, a short computation gives
$w_{,xx}=\sum_j d_j\,2b_{j+1}b_{j+2}=-\kappa$ for every triangle, and
similarly for the other two conditions of \eqref{eq:ka4}; the general case
follows by linearity.  Thus the reading \eqref{eq:ka3j} satisfies the paper's
own Eq.~(4) identically, while the $i$-tied reading does not.
\end{enumerate}

Note the contrast with Section~\ref{sec:min3}: the three free parameters of
the quadratic deflection are fixed here by the three \emph{interior}
differential conditions \eqref{eq:ka4}, not by edge conditions.  For the
correction factor, Kikuchi--Ando simply retain the classical $k=5/6$ [their
Eq.~(2)].

\subsection{Comparison of the two triangles}
\label{sec:comparison}

We now compare the two elements concretely, at the level any element
implementer works at: the interpolation formulas and the resulting element
matrices.

\paragraph{Step 1: closed form of the KA bubble coefficients.}
Fix $j$ in \eqref{eq:ka3j} and abbreviate $g_i := b_i c_j - c_i b_j$.  The
three numbers $g_i$ satisfy, by \eqref{eq:sumzero} and \eqref{eq:cross}:
\begin{enumerate}[label=(\roman*),leftmargin=2.2em,itemsep=1pt]
\item $g_j=0$ (the two terms cancel identically);
\item $g_{j+1}+g_{j+2}+g_j = c_j\sum_i b_i - b_j\sum_i c_i = 0$,
      hence $g_{j+1}=-g_{j+2}$;
\item $g_{j+2} = b_{j+2}c_j-c_{j+2}b_j = \dfrac1{2A}$,
      since $(j{+}2,\,j,\,j{+}1)$ is cyclic.
\end{enumerate}
Therefore only the difference of the $i=j{+}1$ and $i=j{+}2$ terms survives
in the $i$-sum of \eqref{eq:ka3j}, and
\begin{equation}
d_j
= 2A^2\cdot\frac1{2A}
\Bigl[(\varphi_{j+2} c_j-\psi_{j+2} b_j)-(\varphi_{j+1} c_j-\psi_{j+1} b_j)\Bigr]
= A\bigl[c_j(\varphi_{j+2}-\varphi_{j+1}) - b_j(\psi_{j+2}-\psi_{j+1})\bigr].
\label{eq:djclosed}
\end{equation}

\paragraph{Step 2: the two deflection fields are identical.}
Substituting \eqref{eq:djclosed} into \eqref{eq:ka3j} and renaming the
summation index by $(i,j,k)=(j{+}1,\,j{+}2,\,j)$ (cyclic) turns the KA
deflection, term by term, into the MIN3 expression \eqref{eq:wmin3}:
\begin{equation}
w^{\KA} = w^{\MIN}.
\label{eq:identical}
\end{equation}
In other words, the interior conditions \eqref{eq:ka4} of 1971 place each
edge bubble at exactly the mid-edge value \eqref{eq:wmid2} that the edge
constraint \eqref{eq:th46} of 1985 prescribes.

\paragraph{Step 3: common explicit shape functions.}
Collecting the coefficients of the nine degrees of freedom in
\eqref{eq:wmin3}, both elements interpolate the deflection by one and the
same set of shape functions:
\begin{equation}
\boxed{\;
w = \sum_{i=1}^3\Bigl[\, w_i\,L_i
 \;+\; \varphi_i\, A\,L_i\bigl(c_jL_k - c_kL_j\bigr)
 \;+\; \psi_i\, A\,L_i\bigl(b_kL_j - b_jL_k\bigr) \Bigr],
\qquad (i,j,k)\ \text{cyclic},
\;}
\label{eq:shape}
\end{equation}
with $\varphi=\sum_i\varphi_iL_i$ and $\psi=\sum_i\psi_iL_i$.  Formula
\eqref{eq:shape} is elementary to check against either source: the rotation
shape functions vanish at all three vertices; at the midpoint of the edge
$(i,j)$ their values $\mp Ac_k/4$ and $\pm Ab_k/4$ reproduce
\eqref{eq:wmid2}; and differentiating \eqref{eq:shape} twice reproduces the
interior conditions \eqref{eq:ka4}.  Any reader who codes \eqref{eq:shape}
and the published formulas of the two papers side by side will obtain
coefficient-wise identical fields.

\paragraph{Step 4: identity of the element stiffness matrices.}
Since KA and MIN3 share the rotation interpolation and the deflection shape
functions \eqref{eq:shape}, their element stiffness matrices coincide: for
every non-degenerate triangle and every common shear correction factor
$k>0$,
\begin{equation}
\Ke_{\KA}(k) \;=\; \Ke_{\MIN}(k).
\label{eq:Kequal}
\end{equation}
Indeed, the bending stiffness $\mathbf{K}_b=A\,\Bb^\top\Db\Bb$ is shared
(Section~\ref{sec:analysis}), and the $2\times9$ shear strain operator
$\Bs(L)$, obtained by differentiating \eqref{eq:shape} and adding the linear
rotations, is the same for both elements; hence, for any common
$\Ds=k\,Gt\,\mathbf{I}_2$, so is the shear stiffness
$\mathbf{K}_s=\int\Bs^\top\Ds\Bs\,dA$.

\begin{remark}
The identity survives numerical quadrature: $\Bs$ is linear in the area
coordinates, the shear-energy integrand is quadratic, and any rule exact for
quadratics (e.g., the standard three-point triangle rule) integrates it
exactly --- so the equivalence holds for the \emph{implemented} matrices, not
merely for the continuum forms.  I have also confirmed the identity
computationally, in exact rational arithmetic and in floating point on large
samples of random triangles, where the two stiffness matrices agree to
machine precision; since \eqref{eq:Kequal} follows directly from the shared
shape functions, those details are omitted here.
\end{remark}

\paragraph{The one remaining difference: the shear correction factor.}
By \eqref{eq:Kequal}, the two \emph{published} elements can differ only
through $\Ds=k\,Gt\,\mathbf{I}_2$, i.e., through the scalar $k$ --- and here
the two papers genuinely part ways, entirely to the advantage of
\cite{tessler1985}.  Kikuchi--Ando retain the classical $k=5/6$; the shear
stiffness then grows like $t^{-2}$ relative to the bending stiffness, and the
1971 element locks for thin plates.  Tessler--Hughes replace $k$ by the
element-dependent factor $k_{\mathrm{tot}}=\tfrac56\phi^2$ [their
Eqs.~(6.21)--(6.22), with $C=2$], where $\phi^2\sim t^2$ as $t\to0$ keeps the
shear penalty bounded relative to bending, so MIN3 does not lock.  Equipping
the KA element with the same factor reproduces MIN3 exactly.  It deserves
emphasis that
this correction factor is not a minor tuning device: it is precisely the
ingredient that turns a locking element into a uniformly reliable one, and it
was introduced in \cite{tessler1985} together with the analysis and the
numerical evidence supporting it.

\paragraph{Placement in the Lyly equivalence class.}
MIN3 is not an isolated construction: its relation to other successful
nine-DOF triangles was clarified by Lyly in a careful comparative study
\cite{lyly2000}.  That paper considers three triangular elements for the RM
model --- MIN3 \cite{tessler1985}, the stabilised MITC3 of Brezzi, Fortin and
Stenberg \cite{brezzi1991}, and the linked-interpolation element T3BL of Xu
and of Auricchio--Taylor --- and shows that the differences between them are
marginal: the bilinear forms of the stabilised MITC3 and of MIN3 are
\emph{equivalent} (and their implementation may be simplified by reduced-order
numerical integration), while T3BL, after elimination of its internal degrees
of freedom, is essentially the same method as the other two with reduced
integration.  Lyly then exhibits all three as members of one general
stabilised formulation, for which he proves stability and optimal-order
convergence; MIN3, originally proposed on engineering grounds, thereby
acquires a rigorous convergence theory (for the stabilised choice of the
shear factor).  Combined with \eqref{eq:Kequal}, this means that the
Kikuchi--Ando (1971) element, used with the same shear factor, belongs to the
Lyly equivalence class of MIN3, the stabilised MITC3, and T3BL.  Predating
MIN3 by fourteen years, it is the earliest known member of this class, and
through \cite{lyly2000} it inherits, with the stabilised factor, the
stability and convergence theory of that class.

\subsection{Quadrilateral analogues}
\label{sec:quad}

On four-node, 12 DOF quadrilaterals the two guiding ideas lead to
\emph{different} elements.  Tessler and Hughes first developed their method
on the quadrilateral MIN4 \cite{tessler1981}: eight-node serendipity
deflection, bilinear rotations, and the mid-side deflections condensed by the
edge constraint \eqref{eq:th46} on the four edges.  Kikuchi and Ishii
\cite{kikuchiishii1999} start instead from the \emph{full} biquadratic
deflection, whose internal bubble $(1-\xi^2)(1-\eta^2)$ is needed to
represent all pure-bending states on a non-parallelogram element; the five
extra parameters are eliminated by the Kirchhoff-mode identity
$\partial^2 w/\partial s^2=-\partial\theta_s/\partial s$ along the four
edges \emph{and} the two interior coordinate axes --- interior conditions in
the spirit of 1971.  Both elements use an element-dependent shear correction
factor against locking.

When two nodes coalesce, the Kikuchi--Ishii quadrilateral (and likewise the
Hughes--Tezduyar quadrilateral \cite{hughestezduyar1981}) degenerates
\emph{exactly} into the KA triangle --- hence, by \eqref{eq:Kequal}, into
MIN3 --- whereas the degenerate MIN4 has rational shape functions that depend
on the coalesced node pair \cite{kikuchiishii1999}.  Thus the two families
differ on general quadrilaterals yet collapse onto the \emph{same} triangle;
Section~\ref{sec:whyproof} explains why the triangle is special.

According to Prof.\ Kikuchi's recollection, the underlying idea goes back to
Greimann and Lynn \cite{greimann1970} (1970), a rarely cited paper in the nuclear-engineering literature.  For a rectangle with bilinear
rotations, they condensed an eight-term serendipity deflection by requiring
constant transverse shear, $\partial Q_x/\partial x=\partial Q_y/\partial
y=0$, obtaining a conforming 12 DOF element: a deflection one order richer
than the rotations, condensed by a constant-shear constraint, was thus
already present in 1970.

\section{Why the Two Guiding Ideas Coincide: a Proof Without Shape Functions}
\label{sec:whyproof}

Section~\ref{sec:comparison} verified the equivalence by direct computation.
This section explains \emph{why} it had to happen, by a short argument that
uses neither shape functions nor element matrices; readers interested only in
the computational result may skip it.

Both constructions start from linear rotations and a \emph{quadratic}
deflection $w$ taking the nodal values $w_1,w_2,w_3$ at the vertices.  A
quadratic in two variables has six coefficients, so three parameters remain
free, and each paper fixes them by three scalar conditions: Kikuchi--Ando by
the \emph{interior} condition \eqref{eq:ka4}, Tessler--Hughes by the
\emph{boundary} condition \eqref{eq:th46} on the three edges.  That both
select the \emph{same} deflection has a transparent reason: both conditions
are statements about one and the same object, the symmetric part of the
gradient of the shear strain.

Throughout this section $w$ is quadratic and
$\bm\varphi:=(\varphi,\psi)^\top$ is linear, so the shear strain
$\bm\gamma=\nabla w+\bm\varphi$ is a linear vector field and its gradient is
constant.  Define the constant symmetric $2\times2$ tensor
\begin{equation}
\bS \;:=\; \operatorname{sym}\nabla\bm\gamma
\;=\; \nabla^2 w + \operatorname{sym}\nabla\bm\varphi
\;=\;
\begin{bmatrix}
w_{,xx}+\varphi_{,x} & w_{,xy}+\half(\varphi_{,y}+\psi_{,x})\\[2pt]
w_{,xy}+\half(\varphi_{,y}+\psi_{,x}) & w_{,yy}+\psi_{,y}
\end{bmatrix}.
\label{eq:S}
\end{equation}
Here, the Hessian $\nabla^2w$ is automatically symmetric; the antisymmetric part
of $\nabla\bm\varphi$ --- an infinitesimal rotation --- cannot be affected by
any choice of $w$ and plays no role in either condition.

Two elementary observations connect \eqref{eq:ka4} and \eqref{eq:th46} to
$\bS$:
\begin{enumerate}[label=(\alph*),leftmargin=2.2em,itemsep=2pt]
\item The Kikuchi--Ando condition \eqref{eq:ka4} says precisely
$\bS=\mathbf{0}$: its three scalar equations are the three independent
entries of \eqref{eq:S}.
\item Along an edge with unit tangent $\mathbf{t}$, the tangential shear
strain is $\gamma_s=\mathbf{t}^\top\bm\gamma$, and its arc-length derivative
is the directional derivative
$\partial_s\gamma_s
=\mathbf{t}^\top(\nabla\bm\gamma)\,\mathbf{t}
=\mathbf{t}^\top \bS\,\mathbf{t}$,
since a quadratic form sees only the symmetric part of a matrix.  The
Tessler--Hughes condition \eqref{eq:th46} therefore says
\[
\mathbf{t}_e^\top\, \bS\, \mathbf{t}_e = 0
\qquad\text{for the three edge directions } \mathbf{t}_1,\mathbf{t}_2,\mathbf{t}_3 .
\]
\end{enumerate}
So Kikuchi--Ando annihilate $\bS$ outright, while Tessler--Hughes annihilate
only its quadratic form in the three edge directions.  The two are equivalent
by the following classical fact.

\begin{remark}[Three directions determine a binary quadratic form]
\label{rem:three}
Let $\bS$ be a symmetric $2\times2$ matrix and let
$\mathbf{t}_1,\mathbf{t}_2,\mathbf{t}_3$ be three pairwise non-parallel
directions in the plane.  If $\mathbf{t}_e^\top\bS\,\mathbf{t}_e=0$ for
$e=1,2,3$, then $\bS=\mathbf{0}$.  Indeed, the map
$\mathbf{v}\mapsto q(\mathbf{v})=\mathbf{v}^\top\bS\,\mathbf{v}$ is a
homogeneous quadratic polynomial in two variables.  Since $q(\mathbf{v})$ 
factors (over the complex numbers) into two linear homogeneous forms,  
$q(\mathbf{v})=0$ forces one of the two factors to vanishes on
two lines of $\mathbf{t}_1,\mathbf{t}_2,\mathbf{t}_3$  through the origin, which implies this factor to be zero.  Therefore, $q(\mathbf{v})\equiv 0$ for all $\mathbf{v}$, and a symmetric matrix
is recovered from its quadratic form by polarisation ( $\bS_{11}=f(e_1), \bS_{22}=f(e_2),  2 \bS_{12}=f(e_1+e_2)-f(e_1)-f(e_2)$ ), whence
$\bS=\mathbf{0}$.  Note an argument of LDL decomposition of $\bS$ can also validate this result.
\end{remark}

\paragraph{The interior and boundary conditions select the same deflection.}
Fix a non-degenerate triangle, the linear rotation field $\bm\varphi$, and
the vertex values $w_1,w_2,w_3$, and consider quadratic deflections $w$
taking these vertex values.  Then the Kikuchi--Ando interior condition
\eqref{eq:ka4} and the Tessler--Hughes edge condition \eqref{eq:th46} on all
three edges are equivalent, and at most one such $w$ satisfies them.  Hence
the KA and MIN3 deflection fields coincide for every triangle and every set
of nodal degrees of freedom.  The reasoning is as follows.
\begin{enumerate}[label=(\roman*),leftmargin=2.2em,itemsep=1pt]
\item \emph{Same condition.}  By observation (a), \eqref{eq:ka4} is
$\bS=\mathbf{0}$; by observation (b), \eqref{eq:th46} is
$\mathbf{t}_e^\top\bS\,\mathbf{t}_e=0$ for the three edge directions.  The
former clearly implies the latter; conversely, the three edges of a
non-degenerate triangle are pairwise non-parallel, so
Remark~\ref{rem:three} gives $\bS=\mathbf{0}$.
\item \emph{Uniqueness.}  If $w$ and $\widetilde w$ both satisfy
\eqref{eq:ka4} with the same vertex values, their difference
$\delta=w-\widetilde w$ satisfies $\nabla^2\delta=\mathbf{0}$, so it is
affine; since it vanishes at the three non-collinear vertices,
$\delta\equiv0$.
\item \emph{Conclusion.}  The KA field satisfies \eqref{eq:ka4} by
construction (Section~\ref{sec:ka}(b)), and the MIN3 field satisfies
\eqref{eq:th46} by construction [T--H Eqs.~(4.6)--(4.8)], hence also
\eqref{eq:ka4} by (i).  Both take the vertex values $w_i$, so by (ii) they
are the same polynomial.
\end{enumerate}

\paragraph{Interpretation.}
The interior condition annihilates the constant tensor $\bS$ directly; the
boundary condition tests the same tensor against the three edge directions,
and three directions are exactly enough to determine it.  This is a
triangle-specific fact: on a quadrilateral, four edge directions
overdetermine $\bS$, which is one way of seeing why the two ideas part ways
for other element shapes (cf.\ Section~\ref{sec:quad}).  Mechanically,
$\bS=\operatorname{sym}\nabla\bm\gamma=\mathbf{0}$ means that the linear
shear strain field $\bm\gamma$ can vary over the element only like an
infinitesimally rigid field.  Kikuchi--Ando phrase this as the exact
representation of pure bending (zero parasitic shear under constant-curvature
data); Tessler--Hughes phrase it edge-wise as constant tangential shear.

\section{Concluding remarks}
\label{sec:conclusion}

The Kikuchi--Ando triangle of 1971 and the MIN3 triangle of 1985 are one and
the same element whenever a common shear correction factor is used
(Eq.~\eqref{eq:Kequal}); the two published elements differ only in that
factor, whose element-dependent form --- introduced by Tessler and Hughes ---
removes the thin-plate locking from which the 1971 element suffers, and
entirely explains the different practical fortunes of the two papers.

The two derivations arise from genuinely different approaches --- one may say
that MIN3 reflects practical interpolation considerations on the element
boundary, while KA reflects a mathematical consistency requirement in the
element interior --- and the fact that they land on the same element is, in
my view, evidence of the naturalness of the construction rather than a
corrective to either paper.  Section~\ref{sec:whyproof} shows that on a
triangle the two principles are mathematically the same constraint, viewed
once from the inside and once from the boundary; on quadrilaterals they part
ways, which makes the comparison of the quadrilateral relatives
(Section~\ref{sec:quad}) an interesting subject for a separate study.

\medskip

{\bf Acknowledgement} The author would like to express his sincere 
gratitude to Prof. Kikuchi for his careful reading of the manuscript.

\bibliographystyle{unsrt}
\bibliography{references,note_refs}

\end{document}